\documentclass[12pt, reqno]{amsart}

\usepackage[a4paper,top=2.5cm,bottom=2.5cm,left=2.75cm,right=2.75cm,marginparwidth=1.75cm]{geometry}

\usepackage{amsmath}
\usepackage{amsthm}
\usepackage{amsfonts}
\usepackage{amssymb}
\usepackage{mathtools}
\usepackage[mathscr]{euscript}
\usepackage{bm}
\usepackage[table]{xcolor}
\usepackage[all,cmtip]{xy}
\usepackage{enumitem}
\usepackage{tikz}  
\usepackage{tikz-cd}
\usepackage{graphicx}
\usepackage{scalerel}
\usepackage{microtype}
\usepackage{comment}
\usepackage{etoolbox}

\patchcmd{\abstract}{\global\let\abstract\relax}{\global\let\abstract\relax
  \par\addvspace{\baselineskip}
  \noindent\footnotesize\textbf{Mathematics Subject Classification (2020):} \@subjclass
  \par\addvspace{0.5\baselineskip}
  \noindent\footnotesize\textbf{Keywords:} \@keywords
}{}{}

\usepackage{verbatim}
\usepackage[colorlinks]{hyperref}
\hypersetup{
    colorlinks,
    citecolor=magenta,
    filecolor=red,
    linkcolor=blue,
    urlcolor=purple,
    pdftitle={Rationality of Verra fourfolds via Fano fourfolds of type K3-29},
    pdfauthor={Augustinas Jacovskis, Reinder Meinsma and Riccardo Moschetti},
}

\usepackage[T2A,T1]{fontenc}
\DeclareSymbolFont{cyrillic}{T2A}{cmr}{m}{n}
\DeclareMathSymbol{\Sha}{\mathalpha}{cyrillic}{216}

\usepackage{comment}
\usepackage{array}
\usepackage{tikz-cd}

\definecolor{citation}{rgb}{0,.40,.80}
\definecolor{reference}{rgb}{.80,0,.40}
\definecolor{todogray}{HTML}{E4E4E4}

\numberwithin{equation}{section}

\theoremstyle{plain}
\newtheorem{theorem}{Theorem}[section]
\newtheorem{lemma}[theorem]{Lemma}
\newtheorem{proposition}[theorem]{Proposition}
\newtheorem{corollary}[theorem]{Corollary}
\newtheorem{conjecture}[theorem]{Conjecture}

\theoremstyle{definition}
\newtheorem{definition}[theorem]{Definition}
\newtheorem{example}[theorem]{Example}
\newtheorem{remark}[theorem]{Remark}

\newtheorem*{remark*}{Remark}

\newcommand{\set}[1]{\left\{ \, #1 \, \right\}}

\newcommand{\Db}{\mathrm{D^b}}

\DeclareMathOperator{\Pic}{Pic}
\DeclareMathOperator{\NS}{NS}

\newcommand{\function}[5]{\begin{array}{lrcl} 
#1: & #2 & \longrightarrow & #3 \\
    & #4 & \longmapsto & #5 \end{array}
}

\DeclareMathOperator{\End}{End}

\DeclareMathOperator{\Aut}{Aut}

\DeclareMathOperator{\Bl}{Bl}
\DeclareMathOperator{\dv}{div}
\DeclareMathOperator{\res}{res}

\DeclareMathOperator{\Jac}{J}

\DeclareMathOperator{\Br}{Br}

\newcommand{\rk}{\mathrm{rk}}

\docsvlist{A,B,C,D,E,F,G,H,I,J,K,L,M,N,O,P,Q,R,S,T,U,V,W,X,Y,Z} 

\docsvlist{A,B,C,D,E,F,G,H,I,J,K,L,M,N,O,P,Q,R,S,T,U,V,W,X,Y,Z} 

\newcommand{\bC}{\mathbf{C}}

\newcommand{\bZ}{\mathbf{Z}}
\newcommand{\bP}{\mathbf{P}}

\newcommand{\bL}{\mathbf{L}}

\usepackage[numbers]{natbib}
\begin{document}
\addtocontents{toc}{\protect\setcounter{tocdepth}{1}}

\title[Rationality of Verra fourfolds via Fano fourfolds of type K3-29]{Rationality of Verra fourfolds via Fano fourfolds of type K3-29}

\author[Augustinas Jacovskis, Reinder Meinsma and Riccardo Moschetti]{Augustinas Jacovskis, Reinder Meinsma and Riccardo Moschetti}
\address{Jacovskis: Institute of Theoretical Physics and Astronomy, Vilnius University, Saulėtekio av. 3, Vilnius 10257, Lithuania}
\email{\texttt{augustinas.jacovskis@ff.vu.lt}}
\address{Meinsma: Fakultät für Mathematik und Informatik,
Universität des Saarlandes,
Campus E2.4, 66123 Saarbrücken, Germany
}
\email{\texttt{meinsma@math.uni-sb.de}}
\address{Moschetti: Department of Mathematics F. Casorati, University of Pavia, via Ferrata 5, 27100 Pavia, Italy} 
\email{\texttt{riccardo.moschetti@unipv.it}}
\begin{abstract}
  For a large class of Verra fourfolds, we prove the analogue of Kuznetsov's conjecture: a Verra fourfold is rational if and only if its Kuznetsov component is equivalent to the derived category of an untwisted K3 surface. 
\end{abstract}

\maketitle

\tableofcontents
\section{Introduction}

A \textit{Verra fourfold} is a double cover $V_4 \to \bP^2 \times \bP^2$ branched in a divisor of bidegree $(2,2)$. Verra fourfolds, along with cubic fourfolds, Gushel--Mukai fourfolds, and K\"uchle's fourfolds of type c5, are Fano fourfolds of K3-type for which the rationality question is not yet fully resolved. 

Especially for cubic fourfolds, the rationality question has been a driving force behind mathematical research in this area. This culminated in the work of Katzarkov--Kontsevich--Pantev--Yu \cite{KKPY}, where very general cubic fourfolds were finally shown to be irrational using the theory of Hodge atoms. 

However, two of the main conjectures regarding (bi)rationality of cubic fourfolds were not yet fully settled. These two conjectures posit that the birational geometry of a cubic fourfold $X$ can be recovered from a certain piece of the bounded derived category of coherent sheaves $\Db(X)$. The category $\Db(X)$ contains an admissible K3-subcategory $\cA_X$ called the \textit{Kuznetsov component.} The conjectural relationships between $\cA_X$ and the birational geometry of $X$ are as follows: 

\begin{conjecture}[Kuznetsov's Conjecture, {\cite[Conjecture 1.1]{Kuzcub}}] \label{conj: Kuznetsov conjecture for cubic fourfolds INTRO}
    A cubic fourfold is rational if and only if there is a K3 surface $S$ and an equivalence $\cA_X \simeq \Db(S)$.
\end{conjecture}
\begin{conjecture}[Huybrechts's Conjecture {\cite[Conjecture 2.5]{HuybrechtsUpdate}}] \label{conj: Huybrechts conjecture for cubic fourfolds}
    Two cubic fourfolds are birational as soon as their Kuznetsov components are equivalent:
    \[
    \cA_X \simeq \cA_Y \implies X \overset{\sim}{\dashrightarrow} Y.
    \]
\end{conjecture}

The derived category of a Verra fourfold $V_4$ also contains an admissible K3-subcategory $\cA_{V_4}$. It therefore makes sense to generalise Kuznetsov's conjecture to this setting: 

\begin{conjecture}[Analogue of Kuznetsov's conjecture for Verra fourfolds] \label{conj:analogue_kuznetsov_rationality}
    A Verra fourfold $V_4$ is rational if and only if there exists a K3 surface $S$ and an equivalence $\cA_{V_4} \simeq \Db(S)$.
\end{conjecture}

Similarly, one can write down an analogue of Huybrechts's conjecture for Verra fourfolds, positing that Verra fourfolds with equivalent Kuznetsov components should be birational. In fact, for very general Verra fourfolds we have a categorical Torelli theorem: an equivalence of their Kuznetsov components implies that there is an isomorphism between the Verra fourfolds by \cite[Theorem 7.2]{JM}. A similar categorical Torelli theorem is also known for very general cubic fourfolds \cite[Corollary 3.6]{Huy17}.  

A key difference between cubic fourfolds and Verra fourfolds is that the Kuznetsov component of a Verra fourfold is always equivalent to the derived category of a twisted K3 surface. For cubic fourfolds, this need not be the case.

In fact, any Verra fourfold has two natural associated twisted K3 surfaces, which are recovered from the projection maps $p_i\colon V_4 \to \bP^2$ where $i = 1,2$. These projection maps $p_i$ are quadric surface bundles with a sextic discriminant curve $C_i \subset \bP^2$. This means that the Hilbert scheme $\cF(V_4/\bP^2)$ of lines contained in fibres of $p_i$ is a $\bP^1$-bundle over a K3 surface $S_i$, which comes with a natural polarisation $H_i$ of degree $H_i^2 = 2$. This $\bP^1$-bundle determines a Brauer class $\alpha_i \in \Br(S_i)_2$. Throughout this paper, we will assume that the discriminant sextics $C_i$ are smooth.

In this way, a Verra fourfold $V_4$ determines two twisted polarised K3 surfaces $(S_1,H_1,\alpha_1)$ and $(S_2,H_2,\alpha_2)$, which we call the \textit{associated twisted polarised K3 surfaces of $V_4$.} The Kuznetsov component $\cA_{V_4}$ satisfies \cite{ADPZ}:
\[
\Db(S_1,\alpha_1) \simeq \cA_{V_4} \simeq \Db(S_2,\alpha_2).
\]

The main result of this paper is the following:
\begin{theorem}[=Theorem \ref{thm: main theorem}]\label{thm: main theorem INTRO}
    Let $V_4$ be a Verra fourfold and let $(S,H,\alpha)$ be one of the two associated twisted polarised K3 surfaces of $V_4$. Assume that $\dv(H) = 1$, i.e. that there exists a divisor $D \in \NS(S)$ such that $D\cdot H \equiv 1 \pmod 2$. Then Conjecture \ref{conj:analogue_kuznetsov_rationality} holds for $V_4$:
    \[
    V_4 \text{ is rational }\iff \text{there exists a K3 surface }S' \text{ such that } \Db(S') \simeq \cA_{V_4}.
    \]
\end{theorem}

\subsection{Idea of the proof}
Fano fourfolds of type K3-29 are smooth intersections of a bidegree $(1,1)$ and a bidegree $(1,2)$ divisor in $\bP^2 \times \bP^4$. For a Fano fourfold of type K3-29 denoted by $X$, the projection map $X \to \bP^2$ is a quadric surface bundle and the map $X \to \bP^4$ is the blow-up with centre given by the blow-up of a degree-8 K3 surface in a single point. It follows that $X$ is rational, since the second projection map is a birational map to $\bP^4$, and $X$ has an associated twisted polarised K3 surface. 

Similarly, a cubic fourfold $X$ containing a plane $P \subset X$ induces a quadric surface bundle $\Bl_P X \to \bP^2$ by projection from $P$. As such, a cubic fourfold containing a plane also has an associated twisted polarised K3 surface.

The main step in the proof of Theorem \ref{thm: main theorem INTRO} is the following:
\begin{theorem}[=Lemma \ref{lem: type I then even or odd}, Proposition \ref{prop: odd or even not neither not both} and Theorem \ref{thm: trichotomy}] \label{thm: odd or even INTRO}
    Let $V_4$ be a Verra fourfold with associated twisted polarised K3 surface $(S,H,\alpha)$ such that $\dv(H) = 1$ and $\alpha$ is non-trivial.
    Then at least one of the following is true.  Moreover, if $\rho(S)=2$, then exactly one of the following is true:
    \begin{itemize}
        \item[(1)] $V_4$ is rational, and there is a Fano fourfold $X \to \bP^2$ of type K3-29 which is birational to $V_4$ over $\bP^2.$
        \item[(2)] There is a cubic fourfold containing a plane $(X,P)$ such that $V_4$ is birational to the quadric surface bundle $\Bl_P(X) \to \bP^2$ over $\bP^2$.
    \end{itemize}
    In both cases, we have an equivalence $\cA_{V_4}\simeq \cA_X $.
\end{theorem}
We note that $V_4$ may or may not be rational in case (2) of Theorem \ref{thm: odd or even INTRO}.

Notice that Verra fourfolds for which $\alpha$ is trivial satisfy Kuznetsov's conjecture, since they are rational and their Kuznetsov components are equivalent to the derived category of an untwisted K3 surface. Recently, some explicit families of such Verra fourfolds have been constructed in \cite{Sta26}.  In case (1) of Theorem \ref{thm: odd or even INTRO}, we prove in Section \ref{sec: K3-29} that the Kuznetsov component of $X$
is equivalent to the derived category of a K3 surface. Since $X$ and $V_4$ have equivalent Kuznetsov components, $V_4$ satisfies Kuznetsov's conjecture in this case.
In case (2) of Theorem \ref{thm: odd or even INTRO}, we rely on Singh's recent proof of Kuznetsov's conjecture for cubic fourfolds containing a plane \cite{Singh} (see also \cite{RS26}). Since $V_4$ and $X$ are birational, we immediately obtain Kuznetsov's conjecture for these Verra fourfolds as well.

\subsection{The generalised Huybrechts conjecture}
We propose a generalisation of Huybrechts's conjecture \ref{conj: Huybrechts conjecture for cubic fourfolds} for cubic fourfolds. 

In this paper, we construct various examples of birational Fano fourfolds of K3-type which whose Kuznetsov components are equivalent, even though they do not belong to the same deformation family, see specifically Theorem \ref{thm: odd or even INTRO}.

We therefore propose the following generalisation of Huybrechts's conjecture, which drops the assumption that $X$ and $Y$ are both cubic fourfolds:
\begin{conjecture}[Generalised Huybrechts's conjecture] \label{conj: generalised Huybrechts conjecture INTRO}
    Let $X$ and $Y$ be Fano fourfolds of derived K3-type (see Definition \ref{def: fano fourfolds of derived k3 type}), and let $\cA_X$ and $\cA_Y$ be admissible K3-subcategories of $\Db(X)$ and $\Db(Y)$, respectively.
    If there is an equivalence $\cA_X \simeq \cA_Y$, then $X$ and $Y$ are birational:
    \[
    \cA_X \simeq \cA_Y \implies X \overset\sim\dashrightarrow Y.
    \]
\end{conjecture}

The converse to this conjecture certainly does not hold, as there are various known families of rational cubic fourfolds which do not all have the same Kuznetsov component.

The results of this paper serve as both motivation and evidence for Conjecture \ref{conj: generalised Huybrechts conjecture INTRO}. 
In fact, both the evidence and the motivation for Conjecture \ref{conj: generalised Huybrechts conjecture INTRO} come from Theorem \ref{thm: odd or even INTRO}. 

There are many other examples for Conjecture \ref{conj: generalised Huybrechts conjecture INTRO}. For example, blowing up a cubic fourfold or Gushel--Mukai fourfold in two different rational centres yields two birational Fano varieties of derived K3-type which are Fourier--Mukai partners, birational, and do not necessarily belong to the same deformation family. Specifically, the deformation families of \cite[\S 4 and \S 5]{BFMT} arise in this way. 

Additionally, \cite[Theorem B]{GRZ} provides examples of birational Fourier--Mukai partners. In that case, one of the Fano fourfolds of K3-type is singular. 

Note that Conjecture \ref{conj: generalised Huybrechts conjecture INTRO} is also a generalisation of \cite[Conjecture 1.7]{KPcones} (which is the analogue of Huybrechts's conjecture for Gushel--Mukai varieties), which Theorem 1.6 in \textit{loc. cit.} provides evidence for.

Our motivation for stating Conjecture \ref{conj: generalised Huybrechts conjecture INTRO} is that a special case of it is a crucial step in the proof of our main theorem. Specifically, the we use the fact that the conjecture holds in the setting of Theorem \ref{thm: odd or even INTRO} to translate Singh's theorem to Verra fourfolds. 

\subsection*{Acknowledgements}
 
A. Jacovskis was supported by Research Council of Lithuania grant P-PD-25-081. This work is a contribution to Project A22 in SFB 195 No. 286237555 of DFG. The third named author is a member of the INdAM group GNSAGA.

\section{Preliminaries}

\subsection{Brauer groups and quadric bundles}
For details on Brauer groups, we refer to \cite{CS}.

Let $X$ be a smooth projective variety. An \textit{Azumaya algebra} on $X$ is a sheaf $\cA$ of $\cO_X$-algebras, which is \'etale locally isomorphic to the sheaf of matrix algebras $M_{n\times n}(\cO_X)$. Two Azumaya algebras $\cA, \cB$ are $\Br$-equivalent if there exist locally free sheaves $\cE$ and $\cF$ on $X$ such that $\cA \otimes \End(\cE) \simeq \cB \otimes \End(\cF).$ The \textit{Brauer group} of $X$ is the group of $\Br$-equivalence classes of Azumaya algebras on $X$, where the group operation is given by the tensor product.

An element of the Brauer group is usually called a Brauer class. Brauer classes of order $2$ are of particular interest to us, because of they connections to $\bP^1$-bundles on $X$. Specifically, a Brauer class $\alpha \in \Br(X)_2$ can be represented by either $M_2(\cO_X)$ (if $\alpha$ is the trivial Brauer class) or by a quaternion algebra. Such a quaternion algebra, in turn, determines a Severi--Brauer variety $P_\alpha \to X$, which is a $\bP^1$-bundle. Moreover, all $\bP^1$-bundles $P \to X$ arise in this way. 

\subsubsection{Quadric bundles}
A quadric bundle is a flat morphism $X \to B$ from a smooth variety $X$ such that the general fibre is a smooth quadric. We are mostly interested in the case $B = \bP^2$, and we will assume this to be the case in what follows.
The rationality question for quadric bundles is a longstanding and central subject of investigation, see for example \cite{BKK,ABB,Kuzcub}. Moreover, quadric bundles were used in \cite{KS} to construct non-trivial examples of $\bL$-equivalent K3 surfaces. Most importantly for the purposes of this paper, there are two well-known examples of quadric surface bundles that arise in the study of Fano fourfolds of K3-type. 

\begin{example}\leavevmode \label{ex: cubic and verra quadric bundles}
    \begin{enumerate}
        \item If $X$ is a cubic fourfold containing a plane $P \subset X$, then the projection from $P$ induces a quadric surface bundle $\Bl_P X \to \bP^2$. 
        \item If $V_4$ is a Verra fourfold, that is, if $V_4$ is a double cover of $\bP^2 \times \bP^2$ branched in a divisor of bidegree $(2,2)$, then $V_4$ actually has two naturally defined quadric surface bundles $V_4 \to \bP^2$ given by the two projection maps.
    \end{enumerate}
\end{example}

The \textit{discriminant locus} of a quadric surface bundle $X \to B$ is  the locus of points $b \in B$ for which the fibres $X_b \subset X$ are singular. In each of the cases in Example \ref{ex: cubic and verra quadric bundles}, the discriminant locus is a sextic curve $C \subset \bP^2$. 

One of the most useful invariants that we can associate to a quadric surface bundle is the data of a twisted surface. For a quadric surface bundle $X \to \bP^2$, we write $\cF(X/\bP^2) \to \bP^2$ for the Hilbert scheme of lines contained in fibres of the bundle $X \to \bP^2$. Since smooth quadric surfaces are isomorphic to $\bP^1 \times \bP^1$, the fibres of $\cF(X/\bP^2) \to \bP^2$ over points not contained in the discriminant curve $C$ are isomorphic to $\bP^1 \sqcup \bP^1$. Fibres over $C$ are isomorphic to $\bP^1$:
\[
\cF(X/\bP^2)_t \simeq \begin{cases}
    \bP^1 \times \bP^1 & \text{if } t \in \bP^2\setminus C \\
    \bP^1 &\text{ if } t \in C.
\end{cases}
\]

If $C$ is a sextic curve, there is a K3 surface $S$ admitting a double cover $\varphi\colon S \to \bP^2$ whose branch locus is equal to $C \subset \bP^2$. In this case, the Stein factorisation of the map $\cF(X/\bP^2) \to \bP^2$ is given by
\[
\xymatrix{
\cF(X/\bP^2) \ar[rr] \ar[dr] && \bP^2 \\
&S \ar[ur]_\varphi&
}
\]
and the map $\cF(X/\bP^2) \to S$ is a $\bP^1$-bundle. Recall that a $\bP^1$-bundle on a K3 surface determines a unique Brauer class $\alpha \in \Br(S)_2$ of order $2$. Finally, the pullback of a line $\ell \in \Pic\bP^2$ determines an ample line bundle $H \in \Pic S$.

\begin{definition}\label{def: associated twisted polarised K3 surface}
    For a quadric surface bundle $X \to \bP^2$ with sextic discriminant curve $C\subset \bP^2$, the triple $(S,H,\alpha)$ consisting of a K3 surface $S$, a polarisation $H \in \Pic S$ of degree $H^2$ and a Brauer class $\alpha \in \Br(S)_2$ of order $2$ is called the \textit{twisted polarised K3 surface associated with $X \to \bP^2$.}
\end{definition}

The twisted polarised K3 surface associated with a quadric bundle is a powerful invariant. Returning briefly to the rationality question for quadric bundles, it is well-known that a quadric surface bundle over $\bP^2$ is rational as soon as the associated Brauer class $\alpha$ vanishes. The converse, however, does not hold. For example, there exist Verra fourfolds for which only one of the two quadric bundles admits a section. These Verra fourfolds are rational, but they also admit a quadric surface bundle without a section.

Moreover, the triple $(S,H,\alpha)$ can be used to recover the generic fibre of the map $X \to \bP^2$, so that two quadric surface bundles with isomorphic associated twisted polarised K3 surfaces are birational over $\bP^2$, see for example \cite{APL,BKK}.

\subsection{Brauer classes of Verra type}
Given a polarised K3 surface $(S,H)$ of degree $2$ and a Brauer class $\alpha \in \Br(S)_2$ of order at most $2$, it is a natural question to ask whether there exists either a Verra fourfold or a cubic fourfold containing a plane for which the triple $(S,H,\alpha)$ arises as an associated twisted polarised K3 surface. This question, at least for the case of Verra fourfolds, was answered in \cite{vGe} for K3 surfaces of Picard rank $\rho = 1$, and later generalised to arbitrary Picard rank in \cite{JM}. We briefly recall the results here.

Recall from Example \ref{ex: cubic and verra quadric bundles} that a Verra fourfold is a double cover $V_4 \to \bP^2 \times \bP^2$ branched in a divisor $V_3 \subset \bP^2 \times \bP^2$ of bidegree $(2,2)$. The divisor $V_3$ is called an \textit{(ordinary) Verra threefold}. The projection maps $V_3 \to \bP^2$ are conic bundles (quadric bundles of relative dimension $1$) whose discriminant loci are sextic curves (the same sextic curves that arise as discriminant loci of the two quadric surface bundles on $V_4$). This means that the restriction of the conic bundle $V_3 \to \bP^2$ to $\bP^2\setminus C$ is a $\bP^1$-bundle over $\bP^2 \setminus C$ and thus induces a Brauer class $\beta \in \Br(\bP^2 \setminus C)_2$. Moreover, there is a natural restriction map $\res\colon \Br(\bP^2 \setminus C)_2 \to \Br(S)_2$, see \cite[Lemma 3.2]{JMM}. 

\begin{lemma}[{\cite[Lemma 5.9]{JM}}]
    Let $V_4$ be a Verra fourfold and let $p_i \colon V_4 \to \bP^2$ be the projection map onto the $i$-th factor, where $i \in \{1,2\}$. Let $V_3$ be the branch locus of the double cover $V_4 \to \bP^2 \times \bP^2$, let $p_i'\colon V_3 \to \bP^2$ be the projection onto the $i$-th factor with discriminant sextic $C_i\subset \bP^2$ and let $\beta_i \in \Br(\bP^2 \setminus C_i)_2$ be the induced Brauer class. Let $(S_i,H_i,\alpha_i)$ be the associated twisted polarised K3 surface of $p_i$. Then we have:
    \[
    \res(\beta_i) = \alpha_i.
    \]
\end{lemma}

The classes $\beta_i$ are never trivial, and conversely any conic bundle $V \to \bP^2$ with non-trivial Brauer class is isomorphic to a Verra threefold \cite{BeauvilleDeterminental} which leads to the following definition:

\begin{definition}[{\cite{JM, JMM}}]
    Let $S$ be a K3 surface and let $H$ be a polarisation on $S$ of degree $H^2 = 2$. Let $\alpha \in \Br(S)_2$. Then the triple $(S,H,\alpha)$ is said to be \textit{of Verra type} if there is a non-trivial Brauer class $\beta \in \Br(\bP^2 \setminus C)_2$ such that $\res(\beta) = \alpha$. Here, $C\subset \bP^2$ is the discriminant sextic of the double cover $\varphi_H \colon S \to \bP^2$ induced by $H$. 
\end{definition}

It follows from the above discussion that a triple $(S,H,\alpha)$ is isomorphic to a twisted polarised K3 surface associated with a Verra fourfold if and only if $(S,H,\alpha)$ is of Verra type. Further investigation into this area requires understanding the restriction map $\res \colon \Br(\bP^2 \setminus C)_2 \to \Br(S)_2$, which we study in Section \ref{sec: Brauer classes associated to quadric bundles}.

\subsection{Fano fourfolds of K3-type}

We recall the definition of a Fano fourfold of K3-type.

\begin{definition} \label{def:Fano_fourfolds_of_K3-type}
\leavevmode
\begin{enumerate}
    \item Let $H = \bigoplus_{i+j = k}H^{i,j}$ be a pure Hodge structure of weight $k$. We say that $H$ is \textit{a Hodge structure of K3-type} if 
    \[
    \forall |p-q| > 2: H^{p,q} = 0, \text{ and }\qquad H^{\frac{k-1}{2},\frac{k+1}{2}} \simeq \bC.
    \]
    \item A Fano fourfold $X$ is said to be \textit{of K3-type} if $H^4(X,\bZ)$ is a Hodge structure of K3-type. Equivalently, we have $h^{3,1}(X) = 1$.
\end{enumerate}
\end{definition}

Both Verra fourfolds and cubic fourfolds are well-known examples of Fano fourfolds of K3-type, but there are many more examples \cite{BFMT}. Perhaps the easiest example is the blow-up of $\bP^4$ in a K3 surface (type C-6 in the convention of \emph{loc. cit.}). Another family of Fano fourfolds of K3-type are called \emph{Fano fourfolds of type K3-29}. These will be introduced in the next section.

More important for us than Definition \ref{def:Fano_fourfolds_of_K3-type}, however, will be the following category-theoretic notion:

\begin{definition} \leavevmode \label{def: fano fourfolds of derived k3 type}

    \begin{enumerate}
        \item A triangulated category $\cA$ is said to be \textit{of K3-type} if the Serre functor $S_\cA$ is isomorphic to the shift $[2]$.
        \item A Fano fourfold $X$ is said to be \textit{of derived K3-type} if there exists an admissible full subcategory $\cA_X \subset \Db(X)$ which is of K3-type.
    \end{enumerate} 
\end{definition}

Again, both Verra fourfolds and cubic fourfolds are examples of Fano fourfolds of derived K3-type. Moreover, for any quadric surface bundle $X \to \bP^2$ whose discriminant locus is a sextic curve $C \subset \bP^2$, and associated twisted polarised K3 surface is $(S,H,\alpha)$, there is a fully faithful embedding $\Db(S,\alpha) \hookrightarrow \Db(X)$ exhibiting $\Db(S,\alpha)$ as an admissible K3-subcategory of $\Db(X)$, making $X$ into a Fano fourfold of derived K3-type \cite{KuzQuad}.  

For Verra fourfolds, the projections $\pi_i$ of $V_4$ to each factor of $\bP^2$ in the base $\bP^2 \times \bP^2$ of the cover yields a quadric surface bundle, and thus two associated twisted K3 surfaces $(S_1, \alpha_1)$ and $(S_2, \alpha_2)$. Kuznetsov's semiorthogonal decomposition formula for quadric fibrations \cite{KuzQuad} gives two semiorthogonal decompositions (see also \cite[\S 5]{CKKM19})
\begin{equation*}
    \Db(V_4) = \langle \Db(S_i, \alpha_i), \pi_i^* \Db(\bP^2) , \pi_i^* \Db(\bP^2) \otimes \cO_{V_4/\bP^2}(1) \rangle ,
\end{equation*}
for $i=1,2$. By \cite{ADPZ}, we have the equivalence $\Db(S_1, \alpha_1) \simeq \Db(S_2, \alpha_2)$. Thus, we take as the definition of the \emph{Kuznetsov component} of a Verra fourfold
\begin{equation*}
    \cA_{V_4} \coloneqq \Db(S_1, \alpha) \simeq \Db(S_2, \alpha_2) .
\end{equation*}

\section{Fano fourfolds of type K3-29}
\label{sec: K3-29}
In this section, we collect some important facts about a certain family of Fano fourfolds, namely Fano fourfolds of type K3-29. These fourfolds are of K3-type, and of derived K3-type, and they naturally arise as quadric surface bundles over $\bP^2$ with sextic discriminant curve.
\subsection{Geometry}
\begin{definition}
    A Fano fourfold of type K3-29 is a smooth intersection of a $(1,1)$-divisor and a $(1,2)$-divisor in $\bP^2 \times \bP^4$. 
\end{definition}

Firstly, we note that Fano fourfolds of type K3-29 are indeed of K3-type. Recall that a Fano fourfold $X$ is of K3-type if $h^{3,1}(X) = 1$. 
It follows from standard computations that the Hodge diamond of a Fano fourfold $X$ of type K3-29 is given by
    \[
    \xymatrix@=0.5em{
    &&&&1&&&& \\
    &&&0&&0&&&\\
    &&0&&2&&0&&\\
    &0&&0&&0&&0&\\
    0&&1&&22&&1&&0\\
    &0&&0&&0&&0&\\
    &&0&&2&&0&&\\
    &&&0&&0&&&\\
    &&&&1.&&&&
    }
    \]
The middle cohomology $H^4(X,\bZ)$ is therefore of K3-type. In fact, there are two (twisted) K3 surfaces that are naturally associated with any Fano fourfold of type K3-29, as described by the following lemma.

\begin{lemma}[{\cite[Section 6]{BFMT}}] \label{lem: k3-29 rational quadric bundle} \leavevmode
    Let $X$ be a Fano fourfold of type K3-29.
    \begin{enumerate}
        \item The composition $X \hookrightarrow \bP^2 \times \bP^4 \to \bP^2$ is a quadric surface bundle. The discriminant locus is a smooth sextic curve $C \subset \bP^2$.
        \item The composition $X \hookrightarrow \bP^2 \times \bP^4 \to \bP^4$ is isomorphic to the blow-up of $\bP^4$ with centre a degree-8 K3 surface $S_8$ blown up in one point.
    \end{enumerate}
\end{lemma}

It follows from Lemma \ref{lem: k3-29 rational quadric bundle} that there are two natural K3 surfaces associated with $X$. One of these K3 surfaces is the obvious $S_8$ which appears as the blow-up centre of a birational map to $\bP^4$. The other associated K3 surface comes with a natural Brauer class; it is the associated twisted K3 surface $(S_2,\alpha_2)$ of the quadric surface bundle $X \to \bP^2$. We explain the connection between $(S_2,\alpha_2)$ and $S_8$ in the following two subsections.

\subsection{Derived categories}
Since Fano fourfolds of type K3-29 arise as quadric surface bundles over $\bP^2$ with sextic discriminant curve, it follows from \cite{KuzQuad} that they are of derived K3-type, i.e. that their derived categories contain an admissible K3-type subcategory. However, these Fano fourfolds have two natural associated (twisted) K3 surfaces. In this subsection, we briefly describe how to recover these K3 surfaces in $\Db(X)$.

Recall that $X$ is a smooth intersection of a $(1,1)$-divisor and a $(1,2)$-divisor in $\bP^2 \times \bP^4$. The projection onto the second factor $X \to \bP^4$ is the blow-up whose centre is the blow-up of a K3 surface $S_8$ in a point $x \in S_8$. 
Let $h_1$ denote the hyperplane class of $\bP^2$ and let $h_2$ be the hyperplane class of $\bP^4$. Let $E$ denote the exceptional divisor class of the blow up $X =\Bl_{\Bl_x S_8} \bP^4$, and let $E'$ denote the exceptional curve of the blow-up $\Bl_x S_8$.

Denote by $\pi \colon X \to \bP^2$ the quadric surface bundle, and denote the maps associated with the blow up of $\bP^4$ as follows:
\[\begin{tikzcd}
	E & X \\
	{\Bl_xS_8} & {\bP^4}
	\arrow["\iota", from=1-1, to=1-2]
	\arrow["p"', from=1-1, to=2-1]
	\arrow["\sigma", from=1-2, to=2-2]
	\arrow[from=2-1, to=2-2]
\end{tikzcd}\]
Denote the maps associated with the blow up of $S_8$ as follows:
\[\begin{tikzcd}
	{E'} & {\Bl_xS_8} \\
	x & {S_8}
	\arrow["{\iota'}", from=1-1, to=1-2]
	\arrow["{p'}"', from=1-1, to=2-1]
	\arrow["{\sigma'}", from=1-2, to=2-2]
	\arrow[from=2-1, to=2-2]
\end{tikzcd}\]

The category $\Db(S_8)$ can be embedded as an admissible subcategory of $\Db(X)$ as follows:

\begin{lemma} \label{lem: S8 in DbX}
    We have the semiorthogonal decomposition
    \begin{equation*}
        \Db(X) = \langle \sigma^* \Db(\bP^4), \iota_* p^* \sigma'^* \Db(S_8), \iota_* p^* \iota'_* p'^* \Db(x)   \rangle .
    \end{equation*}
\end{lemma}
\begin{proof}
    This is two successive applications of Orlov's blow up formula \cite{OrlovBlowUp}.
\end{proof}

On the other hand,  $\pi\colon X \to \bP^2$ is a quadric surface bundle by Lemma \ref{lem: k3-29 rational quadric bundle}. If we denote the associated twisted K3 surface by $(S_2,\alpha_2)$, we obtain the following semiorthogonal decomposition which exhibits $\Db(S_2,\alpha_2)$ as an admissible subcategory of $\Db(X)$:

\begin{lemma}\label{lem: S2 in DbX}
    We have the semiorthogonal decomposition
    \begin{equation*}
        \Db(X) = \langle \Db(S_2, \alpha_2), \pi^* \Db(\bP^2) \otimes \cO_X(h_2), \pi^* \Db(\bP^2) \otimes \cO_X(2h_2) \rangle 
    \end{equation*}
\end{lemma}
\begin{proof}
    This is Kuznetsov's semiorthogonal decomposition formula for quadric fibrations \cite{KuzQuad}. 
\end{proof}

As a result of Lemma \ref{lem: S8 in DbX} and Lemma \ref{lem: S2 in DbX}, there are two natural subcategories of $\Db(X)$ that we could call the Kuznetsov component of $X$, namely (the images of) $\Db(S_8)$ and $\Db(S_2,\alpha_2)$. However, these two choices are equivalent:
\begin{theorem}\label{thm: kuznetsov component of K3-29}
    We have $\Db(S_8) \simeq \Db(S_2, \alpha_2)$. 
\end{theorem}
\begin{proof}
    This is an application of \cite[Theorem 5.5]{KuzQuad}.
\end{proof}

In light of Theorem \ref{thm: kuznetsov component of K3-29}, we define the \emph{Kuznetsov component} of a K3-29 fourfold $X$ by 
\begin{equation}
    \cA_X \coloneqq \Db(S_2, \alpha_2) \simeq \Db(S_8).
\end{equation}

\begin{remark}
    We note that Fano fourfolds of type K3-29 satisfy the analogue of Kuznetsov's conjecture. Namely, such a Fano fourfold $X$ is always rational, and we have $\cA_X \simeq \Db(S_8)$. This fact is essential for the proof of Theorem \ref{thm: main theorem INTRO}.
\end{remark}

\subsection{A refined categorical Torelli theorem for Fano fourfolds of type K3-29}

The classical categorical Torelli statement for Fano fourfolds of type K3-29 would state that two very general fourfolds $X$ and $Y$ with equivalent Kuznetsov components are isomorphic. The following example shows that this does not hold.

\begin{example}
There exist two very general Fano fourfolds $X$ and $Y$ of type K3-29 such that $\cA_X \simeq \cA_Y$ but $X \not\simeq Y$.

Let $(S_8,H)$ be a very general polarised K3 surface of degree $8$, realized as a complete intersection of three quadrics in $\bP^5$. We will construct two non-isomorphic Fano fourfolds of type K3-29 having the same associated K3 surface $S_8$.

Let $x,x' \in S_8$ be two distinct very general points. Since $\Pic(S_8)=\bZ H$, the surface $S_8$ contains no lines. Hence, by \cite[Lemma 3.8]{KS}, the projections from $x$ and $x'$ induce embeddings of $\Bl_x S_8$ and $\Bl_{x'} S_8$ in $\bP^4$.

Let $X$ and $Y$ be the blow-ups of $\bP^4$ along $\Bl_x S_8$ and $\Bl_{x'} S_8$, respectively. By \cite[Lemmas 3.4 and 3.8]{KS}, both $X$ and $Y$ are Fano fourfolds of type K3-29.

To see that $X$ and $Y$ are very general, fix coordinates $(t:y_0:\ldots:y_4)$ on $\bP^5$ such that $x=(1:0:\ldots:0)$. The three quadrics defining $S_8$ can be written as $t\ell_i(y)+q_i(y)=0$ for $i=0,1,2$. By the construction in \cite[Lemma 3.4]{KS}, the fourfold $X$ is defined in $\bP^2 \times \bP^4$ by
$$
\begin{cases}
a_0\ell_0(y) + a_1\ell_1(y) + a_2\ell_2(y)=0,\\
a_0q_0(y) + a_1q_1(y) + a_2q_2(y)=0.
\end{cases}
$$
Conversely, general equations of bidegrees $(1,1)$ and $(1,2)$ give rise to a smooth complete intersection of three quadrics $t\ell_i(y)+q_i(y)=0$ containing $x$. Hence the construction from pointed K3 surfaces dominates the family of Fano fourfolds of type K3-29.

By Theorem \ref{thm: kuznetsov component of K3-29}, we have $\cA_X \simeq \Db(S_8) \simeq \cA_Y$.

Assume now that $X \simeq Y$. Since $X$ has Picard rank two and both projections contract curves, its nef cone is generated by the pullbacks of the hyperplane classes of $\bP^2$ and $\bP^4$. By Lemma \ref{lem: k3-29 rational quadric bundle}, the projection to $\bP^2$ is a quadric surface bundle, whereas the projection to $\bP^4$ is birational. Hence any isomorphism $X \simeq Y$ identifies the birational contractions and induces an isomorphism $\Bl_x S_8 \simeq \Bl_{x'} S_8$.

Since $K_{\Bl_x S_8} \sim E_x$ and $h^0(\Bl_x S_8,K_{\Bl_x S_8})=1$, the exceptional divisor $E_x$ is the unique effective canonical divisor. Thus the isomorphism identifies the exceptional divisors and descends to an automorphism of $S_8$ sending $x$ to $x'$.

However, since $\Pic(S_8)=\bZ H$, we have $\Aut(S_8)=\Aut(S_8,H)$, which is finite since $H^0(S_8,T_{S_8})=0$. Hence, for a general choice of $x,x'$, no such automorphism exists, and we conclude that $X \not\simeq Y$.
\end{example}

Though we will not use it in this paper, we briefly make a diversion to prove a refined categorical Torelli theorem for type K3-29 Fano fourfolds. We say \emph{refined}, because an isomorphism between two members of the deformation family arises from an equivalence of Kuznetsov components and one extra piece of data. 

\begin{theorem}
    Let $X$ and $X'$ be very general Fano threefolds of K3-29 type, the first being a blow up of $\bP^4$ in $\Bl_x S_8$, and the second being a blow up of $\bP^4$ in $\Bl_{x'} S_8'$. Let $\iota \colon E \hookrightarrow\Bl_xS_8$ and $\iota' \colon E' \hookrightarrow \Bl_{x'} S_8$ be the respective exceptional divisors. Suppose there is an equivalence
    \begin{equation*}
        \langle \iota_* \cO_E(-1), \cA_X \rangle \simeq \langle \iota'_* \cO_{E'}(-1), \cA_{X'} \rangle. 
    \end{equation*}
    Then $X \simeq X'$.
\end{theorem}

\begin{proof}
    The Kuznetsov components in the statement of the theorem are really copies of $\sigma^* \Db(S_8)$, and the equivalence of two term semiorthogonal decompositions is really an equivalence 
    \begin{equation*}
       \langle \sigma^*\Db(S_8), \iota_*\cO_E(-1) \rangle =  \Db(\Bl_{x} S_8) \simeq \Db(\Bl_{x'} S'_8) = \langle \sigma'^*\Db(S'_8), \iota'_*\cO_{E'}(-1) \rangle.
    \end{equation*}
    The blow-up $\Bl_x S_8$ evidently contains a $(-1)$-curve, but it is not isomorphic to a relatively minimal elliptic rational surface. Indeed, $K_{\Bl_xS_8}^2 = E^2 = -1$, but for an elliptic surface, the square of its canonical is zero. Thus, by \cite[Theorem 3.2]{KawamataDK} we have $\Bl_x S_8 \simeq \Bl_{x'} S_8'$ inside $\bP^4$, and the result follows. 
\end{proof}

\subsection{Cohomology}
Let $X$ be a Fano fourfold of type K3-29 and let $\pi_1\colon X \to \bP^2$ and $\pi_2 \colon X \to \bP^4$ be the two projection maps. With a slight abuse of notation, we denote the pullbacks of the hyperplane classes $h_1 \in \Pic \bP^2$ and $h_2 \in \Pic \bP^4$ along $\pi_1$ and $\pi_2$ by $h_1$ and $h_2$, respectively.

We let $A \coloneqq \langle h_1^2, h_1 \cap h_2, h_2^2 \rangle \subset H^4(X,\bZ)$ denote the ambient cohomology of $X$ and write
\[
H^4_\mathrm{prim}(X,\bZ) \coloneqq A^\perp \subset H^4(X,\bZ).
\]
From the Hodge diamond of $X$, we can see that $H^4_\mathrm{prim}(X,\bZ)$ is a Hodge structure of K3-type. Moreover, the lattice $A$ is primitive in $H^4(X,\bZ)$ by \cite[Proposition II.2.4.1]{laszlo}. 

Let $(S_2,H_2,\alpha_2)$ be the associated twisted polarised K3 surface of $\pi_1$. Then \cite[Theorem II.3.1]{laszlo} implies that we have a short exact sequence
\[
0 \to H^4_\mathrm{prim}(X,\bZ) \to H^2_\mathrm{prim}(S_2,\bZ)^-(-1) \overset\gamma\to \bZ/2\bZ \to 0
\]
where the first map is a Hodge metric morphism (i.e. it respects both the Hodge structures and the intersection pairings up to a sign). Moreover, similarly to the case of Verra fourfolds discussed in \cite[\S 3.1]{KKM}, the restriction of the map $\gamma$ to the transcendental lattice $T(S_2)$ determines a Brauer class $\alpha \in \Br(S)_2$, and this Brauer class is precisely the Brauer class $\alpha_2$ associated to the quadric surface bundle $X \to \bP^2$. We thus obtain the following lemma:

\begin{lemma} \label{lem: transcendental is twisted k3}
    Let $X$ be a smooth Fano fourfold of type K3-29 and let $\pi_1\colon X \to \bP^2$ be the projection map and denote the associated twisted polarised K3 surface by $(S_2,H_2,\alpha_2)$. Then there is an integral Hodge isometry
    \[
    T(X) \simeq T(S_2,\alpha_2)^-(-1)
    \]
\end{lemma}

Similarly, we can use the second projection $\pi_2\colon X \to \bP^4$ to determine $T(X)$. Recall from Lemma \ref{lem: k3-29 rational quadric bundle} that the projection $\pi_2\colon X \to \bP^4$ is the blow-up whose centre is given by $\Bl_x S_8$, where $S_8$ is a K3 surface of degree $8$ and $x \in S_8$ is a point. We can use the blow-up formula in cohomology to obtain the following by a standard computation:

\begin{lemma} \label{lem: transcendental is k3}
    Let $X$ be a smooth Fano fourfold of type K3-29 and let $\pi_2 \colon X \to \bP^4$ be the second projection map. By Lemma \ref{lem: k3-29 rational quadric bundle}(2), the map $\pi_2$ is the blow-up with centre $\Bl_xS_8$ for some K3 surface $S_8$ of degree $8$. There is a Hodge isometry
    \[
    T(X) \simeq T(S_8)^-(-1).
    \]
\end{lemma}

We immediately recover Theorem \ref{thm: kuznetsov component of K3-29}, this time using Hodge-theoretic methods:
\begin{theorem}
    Let $X$ be a Fano fourfold of type K3-29 with associated twisted K3 surface $(S_2,\alpha_2)$ and associated degree-8 K3 surface $S_8$. Then we have an equivalence
    \[
    \Db(S_2,\alpha_2) \simeq \Db(S_8).
    \]
\end{theorem}
\begin{proof}
    By Lemma \ref{lem: transcendental is k3} and Lemma \ref{lem: transcendental is twisted k3}, there is a Hodge isometry $T(S_8) \simeq T(S_2,\alpha_2)$. This Hodge isometry can be extended to an orientation-preserving Hodge isometry $\tilde{H}(S_8,\bZ) \simeq \tilde{H}(S_2,\alpha_2,\bZ)$ by \cite[Remark 4.10]{HStwisted}, as $S_8$ is untwisted. Therefore $S_8$ and $(S_2,\alpha_2)$ are derived equivalent by the derived Torelli theorem for twisted K3 surfaces \cite[Theorem 0.1]{HScaldararu}.
\end{proof}

\section{Brauer classes associated to quadric bundles} \label{sec: Brauer classes associated to quadric bundles}
Let $(S,H)$ be a polarised K3 surface of degree $H^2 = 2$. The polarisation $H$ defines a double cover $\varphi_H\colon S \to \bP^2$ branched in a sextic curve $C\subset \bP^2$.
In this set-up, there is a natural restriction map
\[
\res\colon \Br(\bP^2 \setminus C)_2 \to \Br(S)_2.
\]
Recall from \cite[Section 3]{JMM} that there is an exact sequence
\[
0 \to (\bZ/2\bZ)^{\rho-r} \to \Br(\bP^2 \setminus C)_2 \to \Br(S)_2 \to (\bZ/2\bZ)^{2-r} \to  0,
\]
where
\[
r= 
\begin{cases}
   1 &\text{if } \dv(H) = 2 \\ 2 &\text{if } \dv(H) = 1. 
\end{cases}
\]
Here, the divisibility of $H$ is taken in the lattice $\NS(S)$.

\begin{definition} \label{def: type I type II}
    Let $(S,H)$ be a polarised K3 surface of degree $2$. Then we say 
    \begin{enumerate}
        \item $(S,H)$ is \textit{of type I} if $\dv(H) = 1$.
        \item $(S,H)$ is \textit{of type II} if $\dv(H)= 2$.
    \end{enumerate}
\end{definition}

We recall the following special case of \cite[Theorem 1.1]{IOOV}.

\begin{theorem} \label{thm: ioov}
    Let $(S,H)$ be a polarised K3 surface of degree $2$, and let $C\subset \bP^2$ be the branch locus of the double cover $\varphi_H \colon S \to \bP^2$. Then there is an exact sequence:
    \[
    0 \to \frac{\Pic S}{H + 2 \Pic S} \to \left(\frac{\Pic C}{\bZ K_C}\right)_2 \overset{\cA}\to \Br(S)_2 \to 0.
    \]
\end{theorem}

Recall that a \textit{theta characteristic} of $C$ is a divisor class $\Theta \in \Pic C$ such that $2\Theta = K_C$. 
There is a canonical bijection
\[
\left(\frac{\Pic C}{\bZ K_C}\right)_2 \simeq J(C)_2 \cup \set{\text{theta characteristics of } C}.
\]

A theta characteristic $\Theta$ is called \textit{even} if $H^0(C,\Theta)$ has even dimension, and otherwise $\Theta$ is \textit{odd}. We now extend this definition to Brauer classes of $S$:

\begin{definition}\label{def: verra even odd}
    Let $(S,H,\alpha)$ be a twisted polarised K3 surface of degree $H^2 = 2$ with Brauer class $\alpha$ of order $2$. Let $C \subseteq \bP^2$ be the branch locus of the double cover $S \to \bP^2$ defined by $H$.

    The triple $(S,H,\alpha)$ is said to be
    \begin{itemize}
        \item[(1)] \textit{of Verra type} if $\alpha$ is the pullback of a non-trivial Brauer class $1 \neq \beta \in \Br(\bP^2\setminus C)_2$;
        \item[(2)] \textit{even} if there is an even theta characteristic $\Theta \in \left(\frac{\Pic C}{\bZ K_C}\right)_2$ such that $\alpha = \cA(\Theta)$;
        \item[(3)] \textit{odd} if there is an odd theta characteristic $\Theta \in \left(\frac{\Pic C}{\bZ K_C}\right)_2$ such that $\alpha = \cA(\Theta)$.
    \end{itemize}
\end{definition}

\begin{remark}
    A triple $(S,H,\alpha)$ as in Definition \ref{def: verra even odd} can be both even and odd. Similarly, it can be neither odd nor even. However, if $\alpha$ is non-trivial, it must belong to at least one of the three categories: it is either of Verra type, even, or odd.
\end{remark}

The following theorem is a combination of \cite[Lemma 5.9]{JM}, \cite{BeauvilleDeterminental}, and \cite{BKK}. See also \cite[Theorem D]{JMM}, \cite[Theorem 0.1]{GvG26}, \cite{IOOV}, and \cite{Sam}.

\begin{theorem}\label{thm: trichotomy}
    Let $(S,H,\alpha)$ be a polarised twisted K3 surface of degree $H^2 = 2$ with a Brauer class $\alpha$ of order $2$.
    \begin{enumerate}
        \item If $(S,H,\alpha)$ is of Verra type, there exists a Verra fourfold $V_4$, one of whose associated twisted polarised K3 surfaces is isomorphic to $(S,H,\alpha)$;
        \item If $(S,H,\alpha)$ is odd, there exists a cubic fourfold $X$ containing a plane $P \subseteq X$ such that $(S,H,\alpha)$ is isomorphic to the twisted polarised K3 surface associated to the quadric surface bundle $\Bl_PX \to \bP^2$;
        \item If $(S,H,\alpha)$ is even, there exists a Fano fourfold $X$ of type K3-29 such that $(S,H,\alpha)$ is isomorphic to the twisted polarised K3 surface associated with the projection $X \to \bP^2$.
    \end{enumerate}
\end{theorem}

\begin{proof}
    By \cite[\S7]{IOOV}, if $\alpha$ is non-trivial, and $\Theta$ is a theta characteristic with $\cA(\Theta) = \alpha$, then $h^0(C,\Theta) = 0$ if $\Theta$ is an even theta characteristic, and $h^0(C,\Theta)=1$ if $\Theta$ is odd.    
    Case (1) follows from \cite[Lemma 5.9]{JM}. Case (2) follows from \cite[Proposition 4.2]{BeauvilleDeterminental} (see also \cite{StellariSingular}), and (3) follows from \cite[\S 7]{IOOV}.
\end{proof}

\begin{remark} \label{rem: trichotomy birational and FM partners}
    In the setting of Theorem \ref{thm: trichotomy}, if the triple $(S,H,\alpha)$ is both of Verra type and even (resp. odd), the Verra fourfold $V_4$ and the Fano fourfold $X$ of type K3-29 (resp. the cubic fourfold) of Theorem \ref{thm: trichotomy} are birational by \cite[Theorem 8.1]{JMM} and have equivalent Kuznetsov components because they have the same associated twisted polarised K3 surface.  
\end{remark}

\begin{corollary}
    Let $V_4$ be a Verra fourfold and let $(S,H,\alpha)$ be one of the two associated polarised twisted K3 surfaces. Suppose $(S,H,\alpha)$ is even. Then $V_4$ is rational.
\end{corollary}
\begin{proof}
    If $\alpha$ is trivial, then $V_4$ is rational. Otherwise, we apply Theorem \ref{thm: trichotomy} to find a Fano fourfold $X$ of type K3-29 whose associated polarised twisted K3 surface is isomorphic to $(S,H,\alpha)$. By \cite[Theorem 1]{APL} (see also \cite[Theorem 8.1]{JMM}), $V_4$ is birational to $X$ over $\bP^2$. Since $X$ is rational by Lemma \ref{lem: k3-29 rational quadric bundle}(2), $V_4$ is rational as well. 
\end{proof}

\subsection{Even or odd Brauer classes of Verra type}
The main goal of this subsection is to prove the following lemma.
\begin{lemma}\label{lem: type I then even or odd}
    Let $(S,H)$ be a polarised K3 surface of degree $H^2 = 2$ and type I (i.e. $\dv(H) = 1$, see Definition \ref{def: type I type II}). Then every non-trivial Brauer class $\alpha \in \Br(S)_2$ of Verra type is even or odd (or both). 
\end{lemma}

To prove Lemma \ref{lem: type I then even or odd}, we need to recall some of the theory of \cite[Section 3]{JMM}. 

Let $(S,H)$ be a polarised K3 surface of degree $2$ and let $C \subset \bP^2$ be the branch locus of the corresponding discriminant double cover $\varphi_H \colon S \to \bP^2$. The purity exact sequence induces an isomorphism $\Jac(C)_2 \simeq \Br(\bP^2 \setminus C)_2$. Moreover, the following diagram commutes:
\[
    \xymatrix{ 
        \Jac(C)_2 \ar@{^(->}[r] \ar[d]^\simeq & \left(\frac{\Pic C}{\bZ K_C}\right)_2 \ar[d]^{\cA} \\ 
        \Br(\bP^2\setminus C)_2 \ar[r]^\res & \Br(S)_2.
    }
\]
Here, $\cA$ denotes the homomorphism from Theorem \ref{thm: ioov}. 
We have the morphism of short exact sequences induced by $\cA$:

\begin{equation} \label{eq: SNAKES}
    \xymatrix{
    0 \ar[r] & \ker(\cA|_{\Jac(C)_2}) \ar[d] \ar[r] & \frac{\Pic S}{\bZ + 2 \Pic S} \ar[d] \ar[r]^{\deg_S} & \bZ/2\bZ \ar[d] & \\
    0 \ar[r] & \Jac(C)_2 \ar[r] \ar[d]^{\cA|_{\Jac(C)_2}} & \left(\frac{\Pic C}{\bZ K_C}\right)_2 \ar[r] \ar[d]^{\cA} & \bZ/2\bZ \ar[r] \ar[d] & 0 \\
    0 \ar[r] & \Br(S)_2 \ar@{=}[r] & \Br(S)_2 \ar[r] & 0 \ar[r] & 0
    }
\end{equation}

The map $\deg_S$ was computed in \cite[Lemma 3.7]{JMM}. It is defined by
\[
\function{\deg_S}{\frac{\Pic S}{H + \Pic S}}{\bZ/2\bZ}{[D]}{D \cdot H \pmod 2.}
\]
In other words, $\deg_S$ is the zero map if and only if $(S,H)$ is of type II (i.e. $\dv(H) = 2$). The following lemma is a direct consequence of this observation.

\begin{lemma}\label{lem: kernel consists of degree 0 line bundles iff type II}
    In the situation described above, we have 
    \[
    \ker(\cA) \subseteq \Jac(C)_2 \iff (S,H) \text{ is of type II.}
    \]
\end{lemma}
\begin{proof}
    The polarised K3 surface $(S,H)$ is of type II if and only if $\deg_S = 0$. It follows from the Snake Lemma that this is equivalent to the statement that the inclusion map $\ker(\cA|_{\Jac(C)_2}) \simeq \ker(\cA)$ is an isomorphism, i.e. that $\ker(\cA) \subseteq \Jac(C)_2$.
\end{proof}
We are now ready to prove Lemma \ref{lem: type I then even or odd}.

\begin{proof}[Proof of Lemma \ref{lem: type I then even or odd}]
    Since $(S,H)$ is of type I, there is a theta characteristic $\Theta 
    \in \left(\frac{\Pic C}{\bZ K_C}\right)_2$ such that $\cA(\Theta) = 1 \in \Br(S)_2$. For any Brauer class $\alpha \in \Br(S)_2$ of Verra type, there is a non-trivial Brauer class $\beta \in \Br(\bP^2 \setminus C)_2$ such that $\res(\beta) = \alpha$. Via the isomorphism $\Br(\bP^2 \setminus C)_2 \simeq \Jac(C)_2$, we may view $\beta$ as a degree-0 line bundle $\cL \in \Jac(C)_2$. The line bundle $\cL + \Theta$ is theta characteristic of $C$ and we have
    \[
    \cA(\cL + \Theta) = \cA(\cL) \cdot \cA(\Theta) = \cA(\cL) = \alpha,
    \]
    thus $(S,H,\alpha)$ is even or odd depending on the parity of $\cL + \Theta$.
\end{proof}

We now apply Lemma \ref{lem: type I then even or odd} to the special case that $S$ has Picard rank $2$:
\begin{proposition}\label{prop: odd or even not neither not both}
    Let $V_4$ be a Verra fourfold with associated twisted polarised K3 surface $(S,H,\alpha)$. Assume $S$ has Picard rank $2$ and $(S,H,\alpha)$ is of type I, and that $\alpha$ has order $2$ in $\Br(S)_2$.
    Then exactly one of the following holds:
    \begin{itemize}
        \item[(1)] $(S,H,\alpha)$ is even, $V_4$ is rational, and there is a Fano fourfold of type K3-29 $X \to \bP^2$ which is birational to $V_4$ over $\bP^2.$
        \item[(2)] $(S,H,\alpha)$ is odd, and there is a cubic fourfold containing a plane $(X,P)$ such that $V_4$ is birational to the quadric surface bundle $\Bl_P(X) \to \bP^2$ over $\bP^2$.
    \end{itemize}
\end{proposition}
\begin{proof}
    The map $\res\colon \Br(\bP^2 \setminus C)_2 \simeq \Br(S)_2$ is an isomorphism in this case. Moreover, the kernel of $$\cA\colon \left(\frac{\Pic C}{\bZ K_C}\right)_2 \to \Br(S)_2$$ is isomorphic to $\bZ/2\bZ$ and is generated by a theta characteristic $\Theta$. It follows that any Brauer class $\alpha \in \Br(S)_2$ has precisely two preimages along $\cA$:
    \[
    \cA^{-1}(\alpha)  = \left\{\cL, \Theta + \cL\right\}
    \]
    where $\cL$ is contained in $\Jac(C)_2$, and $\Theta+ \cL$ is a theta characteristic of $C$. Thus, $(S,H,\alpha)$ is even if $\Theta+\cL$ is even, and in this case $(S,H,\alpha)$ is not odd. Similarly, if $\Theta+\cL$ is odd, then $(S,H,\alpha)$ is odd but not even. The proposition follows from this observation combined with Theorem \ref{thm: trichotomy} and \cite[Theorem 8.1]{JMM}.
\end{proof}

\section{Rationality of Verra fourfolds}
In this section, we prove our main result:
\begin{theorem}\label{thm: main theorem}
    Let $V_4$ be a Verra fourfold with associated twisted polarised K3 surface $(S,H,\alpha)$. Moreover, assume $(S,H,\alpha)$ is of type I. Then the following are equivalent:
    \begin{itemize}
        \item[i)] $V_4$ is rational;
        \item[ii)] There exists a K3 surface $S'$ and an equivalence $\cA_{V_4} \simeq \Db(S')$.
    \end{itemize}
\end{theorem}

One of the main ingredients of the proof of Theorem \ref{thm: main theorem} is the following recent result of Singh:
\begin{theorem}[{\cite[Theorem 1.1]{Singh}}] \label{thm: rationality for cubic fourfolds via verra fourfolds}
    Let $X$ be a cubic fourfold containing a plane and let $A(X) \coloneqq H^{2,2}(X,\bZ)$ denote the algebraic sublattice of $H^4(X,\bZ)$. Then we have:
    \[
    X \text{ is rational} \iff A(X) \text{ is admissible.}
    \]
\end{theorem}

\begin{remark}
    We note that $A(X)$ being admissible means that $X$ is contained in a Hassett divisor $\cC_d$ for some $d$ satisfying the (\textasteriskcentered\textasteriskcentered) property (see \cite{Hassettspecial}). Equivalently, the Kuznetsov component of $X$ is equivalent to the derived category of an untwisted K3 surface by \cite{AT14,Huy17,BLMNPS}. In other words, Theorem \ref{thm: rationality for cubic fourfolds via verra fourfolds} proves Kuznetsov's conjecture for cubic fourfolds containing a plane.
\end{remark}

In fact, the proof of Theorem \ref{thm: rationality for cubic fourfolds via verra fourfolds} is strongly related to the present paper. 
Singh shows that, for cubic fourfolds with $\rk A(X) = 3$, if $A(X)$ is admissible, then there exists a Verra fourfold $V_4$ which is birational to $X$. 
Moreover, one of the two natural quadric surface bundles on $V_4$ admits a section, and therefore $V_4$ and $X$ are both rational. The Verra fourfold $V_4$ is found using the associated twisted polarised K3 surface of the quadric surface bundle $\Bl_P X \to \bP^2$. 

Conversely, the statement that a cubic fourfold is irrational if $A(X)$ is not admissible follows from Gu\'er\'e's work \cite{Gue} based on the theory of Hodge atoms \cite{KKPY}.

We now give the proof of our main theorem.

\begin{proof}[Proof of Theorem \ref{thm: main theorem}]
    Firstly, if $\alpha$ is trivial, then $V_4$ is rational and we have $\Db(S) \simeq \cA_{V_4}$. 
    Therefore, we assume $\alpha$ to be non-trivial. Then by Lemma \ref{lem: type I then even or odd}, the twisted polarised K3 surface $(S,H,\alpha)$ is either even or odd. 
    If it is even, then $V_4$ is birational to a Fano fourfold of type K3-29 by Theorem \ref{thm: trichotomy} and Remark \ref{rem: trichotomy birational and FM partners}. In particular, $V_4$ is rational in this case. Moreover, $(S,\alpha)$ is equivalent to an untwisted K3 surface $S'$ by Theorem \ref{thm: kuznetsov component of K3-29}. 
    
    On the other hand, if $(S,H,\alpha)$ is odd, then $V_4$ is birational to a cubic fourfold $X$ containing a plane $P\subset X$ by Theorem \ref{thm: trichotomy} and Remark \ref{rem: trichotomy birational and FM partners}, and there is an equivalence $\cA_{V_4} \simeq \cA_X$ by Remark \ref{rem: trichotomy birational and FM partners}. 
    Therefore, $V_4$ is rational if and only if $\cA_{V_4}$ is equivalent to the derived category of an untwisted K3 surface by Theorem \ref{thm: rationality for cubic fourfolds via verra fourfolds}.
\end{proof}

\begin{remark}
    The Verra fourfolds for which Kuznetsov's conjecture remains open are those for which both associated twisted polarised K3 surfaces are of type II and are twisted by non-trivial Brauer classes. 

    Indeed, suppose $(S,H,\alpha)$ is of type II, and that $\alpha \neq 1$. If $\alpha$ is of Verra type, then $\alpha$ is neither odd nor even by Lemma \ref{lem: kernel consists of degree 0 line bundles iff type II}. In particular, any Verra fourfold whose associated twisted polarised K3 surface is isomorphic to $(S,H,\alpha)$ is not birational, over $\bP^2$, to a Fano fourfold of type K3-29, nor to a cubic fourfold containing a plane.
\end{remark}

\bibliographystyle{alpha}
{\small{\bibliography{references}}}
\end{document}